\documentclass[11pt,a4paper]{article}
\usepackage[T1]{fontenc}
\usepackage{mathptmx,amsmath,amsthm,microtype}
\usepackage[hmargin=0.90in,vmargin=0.80in]{geometry}
\usepackage[hidelinks]{hyperref}
\hypersetup{pdftitle={Counting Square Permutations via Marked Fixed Points},
            pdfauthor={Yuewen Luo}}
\newtheorem*{theorem}{Theorem}
\newtheorem{lemma}{Lemma}
\newcommand{\sq}{\mathcal P}
\newcommand{\oddset}{\mathcal O}

\begin{document}
\setlength{\abovedisplayskip}{6pt}
\setlength{\belowdisplayskip}{6pt}
\setlength{\abovedisplayshortskip}{3pt}
\setlength{\belowdisplayshortskip}{5pt}
\begin{center}
{\fontsize{18}{22}\selectfont
Counting Square Permutations via Marked Fixed Points\par}
\vspace{10pt}
{\large Yuewen Luo\par}
\vspace{3pt}
{\small Department of Mathematics, University of Toronto\par}
\vspace{8pt}
December 21, 2026
\end{center}

\begin{abstract}
Let $\alpha(m)$ denote the number of square permutations in $S_m$.
In \emph{Bijective Proof Problems}, Stanley~\cite{Stanley}
asks for a bijective proof of the identity
$\alpha(2n+1)=(2n+1)\alpha(2n)$.
Blum~\cite{Blum} proved this identity using generating functions.
Our earlier proof~\cite{Luo} used an adding and swapping construction
and treated three cases separately. Here we give a single bijection
for all three cases by encoding the label of the newly added fixed point
in the odd cycles. The bijection extends to arbitrary permutations
and preserves the number of cycles of each even length.
\end{abstract}

\section{Introduction}

Let $S_m$ be the symmetric group on $[m]=\{1,\ldots,m\}$.
A permutation $w\in S_m$ is a \emph{square} if there exists $u\in S_m$
such that $u^2=w$. Write $\sq_m$ for the set of squares in $S_m$ and
$\alpha(m)=|\sq_m|$.

\begin{theorem}[Blum~\cite{Blum}]
For every positive integer $n$,
\[
  \alpha(2n+1)=(2n+1)\alpha(2n).
\]
\end{theorem}

Our earlier proof~\cite[Theorem~1.10]{Luo} distinguished squares with
only even cycles, only odd cycles, and cycles of both parities.
To treat all three cases together, we use the following criterion.
A permutation is a square if and only if the number of cycles of
length $2j$ is even for every $j\geq 1$~\cite[Remark~1.4]{Luo}.
Thus we are free to rearrange the labels in the odd cycles
as long as the resulting cycles still have odd length.

\section{Two bijections}

For a family $\mathcal C$ of permutations of a finite set $A$, let
\[
  \mathcal C^\bullet=\{(v,x):v\in\mathcal C,\ x\in A,\ v(x)=x\}.
\]
Thus $(v,x)$ is a permutation with one of its fixed points marked.
If $v=(x)\pi$, we also write $\overline{(x)}\pi$ for $(v,x)$.
Let $\oddset(A)$ denote the permutations of $A$ with only odd cycles.

\begin{lemma}[Adding and swapping]\label{add}
For every integer $N\geq 2$, there is a bijection
\[
  F:\sq_{N-1}\times[N]\longrightarrow\sq_N^\bullet
\]
that preserves the number of cycles of each even length.
\end{lemma}

\begin{proof}
Given $(w,x)$, adjoin the fixed point $(N)$ to $w$ and interchange
the labels $x$ and $N$ throughout the cycle decomposition,
as in~\cite[Definition~1.12]{Luo}. If $x=N$, no interchange is needed.
The resulting permutation $v$ fixes $x$. Its even cycles are those
of $w$ up to relabelling, so $v$ is a square. Set $F(w,x)=(v,x)$.

Conversely, given $(v,x)\in\sq_N^\bullet$, interchange $x$ and $N$
and delete the fixed point $(N)$. This recovers a square $w$ on
$[N-1]$ and gives $F^{-1}(v,x)=(w,x)$.
\end{proof}

\noindent\textbf{Example.}
Take $w=(1)(2\;3)(4\;5)(6\;10\;8)(7)(9)\in\sq_{10}$.
For three choices of $x$ we obtain
\[
\begin{aligned}
F(w,2)  &=(3\;11)(4\;5)(1)\overline{(2)}(6\;10\;8)(7)(9),\\
F(w,7)  &=(2\;3)(4\;5)(1)(6\;10\;8)\overline{(7)}(9)(11),\\
F(w,11) &=(2\;3)(4\;5)(1)(6\;10\;8)(7)(9)\overline{(11)}.
\end{aligned}
\]
Erasing the mark would give the same permutation for $x=7$ and $x=11$.
The next lemma shows how to distinguish these choices using only the odd cycles.

\newpage
\begin{lemma}[B\'ona, McLennan and White {\cite[Lemma~2.1]{BMW}}]\label{odd}
For a finite set $A$ of integers with $|A|$ odd, there is a bijection
\[
  \Psi_A:\oddset(A)^\bullet\longrightarrow\oddset(A)
\]
such that the predecessor of $\min A$ in $\Psi_A(\tau,x)$ is $x$.
\end{lemma}

We describe $\Psi_A$ recursively. Identifying $\overline{(x)}\pi$ with $(x,\pi)$,
we use the inverse of the bijection in Chen and Wang~\cite[Lemma~2.3, $r=2$]{CW}.

Let $a=\min A$. If $x=a$, erase the mark. Otherwise write the input as
$\overline{(x)}(a\,U)\rho$, where $U$ may be empty. Appending $x$ to
$(a\,U)$ would make its length even, so we append two labels, $y$ and
then $x$. To find $y$, apply the inverse map to the remaining cycles
$\rho$ on their label set $B$.
\[
  \Psi_B^{-1}(\rho)=\overline{(y)}\eta
  \quad\Longrightarrow\quad
  \Psi_A\bigl(\overline{(x)}(a\,U)\rho\bigr)=(a\,U\,y\,x)\eta.
\]
To invert the rule, mark $a$ if it is fixed. Otherwise, write the output
as $(a\,U\,y\,x)\eta$. Restore $(a\,U)$ and the marked fixed point
$\overline{(x)}$. Only $\overline{(y)}$ and the cycles of $\eta$ enter the
recursive call $\rho=\Psi_B(\overline{(y)}\eta)$. In both directions,
setting aside $(a\,U)$ and $(x)$ leaves a smaller set $B$ of odd cardinality.

\medskip
\noindent\textbf{Example (continued).}
In $F(w,2)$, set aside $(1)$ and $\overline{(2)}$.
Among the remaining odd cycles on $B=\{6,7,8,9,10\}$, the predecessor
of $6$ is $8$, so $y=8$. We have
\[
  \Psi_B^{-1}\bigl((6\;10\;8)(7)(9)\bigr)
  =(6)\overline{(8)}\,\Psi_{\{7,9,10\}}\bigl(\overline{(10)}(7)(9)\bigr)
  =(6)\overline{(8)}(7\;9\;10).
\]
Here $(6)$ stays in place and $\Psi_{\{9\}}^{-1}((9))=\overline{(9)}$ supplies the $9$ in $(7\;9\;10)$. Finally, $8$ and $2$ join $(1)$.

\section{Proof of the theorem}

Put $N=2n+1$. We construct $\Phi=G\circ F$ in two steps, with $F$ given
by Lemma~\ref{add}.
\[
  \sq_{N-1}\times[N]
  \xrightarrow{\ F\ } \sq_N^\bullet
  \xrightarrow{\ G\ } \sq_N.
\]
For $(v,x)\in\sq_N^\bullet$, write $v=E\tau$, where $E$ and $\tau$
are the products of the even and odd cycles of $v$, respectively.
Let $A$ be the set of labels in $\tau$. Since the even cycles occupy
an even number of the $N$ labels, $|A|$ is odd. The marked cycle $(x)$
belongs to $\tau$, so we may apply Lemma~\ref{odd} and define
\[
  G(v,x)=E\,\Psi_A(\tau,x).
\]
The even cycles are unchanged, so the image is a square.
Conversely, split a square into its even and odd cycles as $E\sigma$.
The labels in $\sigma$ determine $A$, and $(\tau,x)=\Psi_A^{-1}(\sigma)$
gives $G^{-1}(E\sigma)=(E\tau,x)$. Thus $\Phi$ is a bijection,
and taking cardinalities proves the theorem.\hfill\qedsymbol

\medskip
\noindent\textbf{Example (concluded).}
Applying $G$ to the three marked permutations gives
\[
\begin{aligned}
\Phi(w,2)  &=(3\;11)(4\;5)(1\;8\;2)(6)(7\;9\;10),\\
\Phi(w,7)  &=(2\;3)(4\;5)(1\;8\;7)(6)(9\;11\;10),\\
\Phi(w,11) &=(2\;3)(4\;5)(1\;8\;11)(6)(7\;9\;10).
\end{aligned}
\]
The last two images are now distinct. In each row the predecessor of $1$ recovers $x$.

\medskip
\noindent\textbf{Remark.}
The bijection extends to $S_{N-1}\times[N]\to S_N$.
It preserves the number of cycles of each even length, so the number of labels
in odd cycles increases from $2k$ to $2k+1$. The cases $k=0$, $k=n$ and
$0<k<n$ give the three identities in~\cite[Theorem~1.10]{Luo}.

\medskip
\noindent\textbf{AI Assistance.}
GPT-6.3 Astra assisted in developing the bijective construction.

\end{document}